\documentclass[12pt, reqno]{amsart}
\usepackage{amssymb,enumitem,needspace}
\usepackage{graphicx}
\usepackage{hyperref}
\hypersetup{colorlinks=true,linkcolor=black,anchorcolor=black,citecolor=black}

\DeclareMathOperator{\tr}{tr}
\DeclareMathOperator{\Pf}{Pf}
\DeclareMathOperator{\adj}{adj}

\newcommand{\sgn}{\mathrm{sgn}}

\usepackage{appendix}
\usepackage{xcolor}
\usepackage{longtable}
\usepackage{float}
\usepackage{tikz}
\usepackage[all]{xy}
\usepackage{mathtools}
\DeclareFontFamily{U}{mathb}{\hyphenchar\font45}
\DeclareFontShape{U}{mathb}{m}{n}{
      <5> <6> <7> <8> <9> <10> gen * mathb
      <10.95> mathb10 <12> <14.4> <17.28> <20.74> <24.88> mathb12
      }{}
\DeclareSymbolFont{mathb}{U}{mathb}{m}{n}
\DeclareMathSymbol{\righttoleftarrow}{3}{mathb}{"FD}

\theoremstyle{plain}
\newtheorem{prop}{Proposition}[]

\newtheorem{theo}[prop]{Theorem}

\newtheorem{lemm}[prop]{Lemma}

\theoremstyle{remark}

\theoremstyle{definition}
\newtheorem{rema}[prop]{Remark}

\numberwithin{equation}{section}

\def\fA{{\mathfrak A}}

\def\fS{{\mathfrak S}}

\def\fS{{\mathfrak S}}

\def\bP{{\mathbb P}}

\def\bC{{\mathbb C}}

\def\End{\mathrm{End}}

\def\lim{\mathrm{lim}}
\def\trdeg{\mathrm{trdeg}}

\def\ch{\mathrm{char}}

\title[Noether's problem]{Noether's problem for alternating groups}

\author[Federico Scavia]{Federico Scavia}
\address{CNRS\\
	Institut Galil\'ee\\
	Universit\'e Sorbonne Paris Nord\\    
	93430, Villetaneuse, France}
\email{scavia@math.univ-paris13.fr}

\author[Yuri Tschinkel]{Yuri Tschinkel}
\address{
  Courant Institute,
  251 Mercer Street,
  New York, NY 10012, USA}
\address{Simons Foundation\\
160 Fifth Avenue\\
New York, NY 10010\\
USA}
\email{tschinkel@cims.nyu.edu}

\author[Zhijia Zhang]{Zhijia Zhang}

\address{
Department of Mathematics, Columbia University, New York, NY 10027, USA
}

\email{zhang.zhijia@columbia.edu}

\date{\today}

\makeatletter
\@namedef{subjclassname@2020}{\textup{2020} Mathematics Subject Classification}
\makeatother


\begin{document}
\setlength{\emergencystretch}{3em}
\raggedbottom

\begin{abstract}
We solve Noether's problem for the natural permutation representations of all alternating groups over arbitrary fields. More precisely, we prove that the invariant field $k(x_1,\ldots,x_n)^{\mathfrak A_n}$ is purely transcendental over $k$ for every field $k$ and every positive integer $n$. Our proof uses a matrix arising from the Calogero--Moser integrable system to construct a transcendence basis of $k(x_1,\ldots,x_n)^{\mathfrak S_n}$ with respect to which the discriminant quadratic extension admits a particularly simple equation.
\end{abstract}

	\maketitle

\section{Introduction}
\label{sect:intro}

The fundamental theorem of symmetric functions implies that, over any field $k$, the field of rational functions in $n$ variables invariant under the symmetric group $\fS_n$ is purely transcendental over $k$. The analogous question for the alternating group $\fA_n$ is one of the most classical instances of Noether's problem, which originated in Emmy Noether's work on rational invariant fields and equations with prescribed Galois group \cite{noether1913,noether1917}.

More precisely, let $n\geq 2$, let $x_1,\ldots,x_n$ be algebraically independent variables over $k$, and let $\fS_n$ act on $k(x_1,\ldots,x_n)$ by permutation of the variables. Writing $y_1,\ldots,y_n$ for the elementary symmetric functions, one has
\[
k(x_1,\ldots,x_n)^{\fS_n}=k(y_1,\ldots,y_n).
\]
If $\ch(k)\ne 2$, the passage from $\fS_n$ to its subgroup $\fA_n$ of index two amounts to adjoining a square root of the discriminant:
\[
k(x_1,\ldots,x_n)^{\fA_n}=k(y_1,\ldots,y_n)(\sqrt{\Delta}),
\]
where $\Delta=\Delta(y_1,\ldots,y_n)$ is the discriminant of the general monic polynomial of degree $n$. Despite this simple description, the rationality of the resulting quadratic extension has proved remarkably elusive.

The rationality of $k(x_1,\ldots,x_n)^{\fA_n}$ is classical for $n\leq 4$ (see \cite{kuyk} in characteristic different from $2$, and \cite[Theorem 7]{hajjakang}). In 1989, Maeda \cite{maeda} settled the case $n=5$ over an arbitrary field. Since then, the rationality problem in degrees $n\geq 6$ has remained open even over the complex numbers. Plans \cite{plans} established a reduction from $\fA_n$ to $\fA_{n-1}$ for the rationality problem of the regular representations in odd degree and characteristic zero. Further progress has largely concerned weaker forms of rationality: Merkurjev \cite[Theorem 6.1]{merkurjev} proved that the classifying stack $B_k\fA_n$ is $\ell$-retract rational for every prime $\ell$ and, very recently, the first author \cite{scavia} established stable rationality of $B_k\fA_6$ when $2$ and $-3$ are nonzero squares in $k$, and of $B_k\fA_7$ under the additional assumption that $\ch(k)=0$. 

In this paper, we give a uniform solution to Noether's problem for the natural permutation representations of all alternating groups, over arbitrary fields.

\begin{theo}\label{thm:main}
Let $k$ be a field and $n\geq 2$. Then the invariant field
\[
k(x_1,\ldots,x_n)^{\mathfrak A_n}
\]
is a purely transcendental extension of $k$. In particular, the classifying stack $B_k\fA_n$ is stably rational.
\end{theo}

Combining Theorem~\ref{thm:main} with the results of Kang--Wang \cite[Theorem 1.4]{kangwang} and Kang--Wang--Zhou \cite{kangwangzhou}, we conclude that $\bC(x_1,\ldots,x_n)^G$ is rational over $\bC$ for every subgroup $G\subseteq\fS_n$ with $n\leq 6$, and for every transitive subgroup $G\subseteq\fS_7$.

Theorem~\ref{thm:main} also settles Noether's problem for the regular representation of every alternating group. More generally, by the No-Name Lemma, the quotient $V/\fA_n$ is rational for every representation $V$ of $\fA_n$ admitting the natural permutation representation as a quotient.

\medskip

Given a finite group $G$ and a faithful representation $V$ of $G$ over $k$, one asks whether the quotient $V/G$ is rational, stably rational, or retract rational. By the No-Name Lemma, the stable birational type of $V/G$ is independent of the choice of $V$. Thus stable rationality of $V/G$ is a property of $G$ alone, commonly expressed as stable rationality of the classifying stack $B_kG$. In contrast to the case of symmetric groups, stable rationality fails in general, even over algebraically closed fields, as demonstrated by the counterexamples of Saltman, Bogomolov, and Peyre \cite{saltman,bogomolov,peyre}.

A conjecture of Bogomolov \cite{bogomolovfinite} predicts the stable rationality of $B_{\bC}G$ for every finite simple group $G$. In this direction, Kunyavski\u{i} \cite{Kunyavski} established the vanishing of the unramified Brauer group of $B_{\bC}G$ for all finite simple groups. Theorem~\ref{thm:main} settles Bogomolov's conjecture for the entire series of alternating simple groups, and in fact goes beyond it in two ways: it establishes rationality, rather than merely stable rationality, in the natural permutation representation, and it does so over an arbitrary ground field.

The proof in \cite{scavia} used equivariant double fibrations to reduce the problem to the rationality of $Q/\fA_6$, where
\[
Q\coloneqq\left\{\sum_{i=1}^6 x_i=\sum_{i=1}^6 x_i^2=0\right\}\subset\bP^5,
\]
and the rationality of this quotient was then established by conic bundle methods.
Our proof of Theorem~\ref{thm:main} takes a different approach, based on a modification of the Lax matrix of the Calogero--Moser integrable system. The key idea is to replace the elementary symmetric functions by a new transcendence basis of the symmetric invariant field, adapted to the quadratic extension corresponding to $\fA_n\subset\fS_n$.

Let $L$ be the Lax matrix of the Calogero--Moser integrable system with all momenta set to zero, let $D=\operatorname{diag}(x_1,\ldots,x_n)$, and set $M=LD$. Using the coefficients of the characteristic polynomial of $M$ and the traces of $DM^{2j}$, we construct algebraically independent symmetric rational functions
\[
c_1,\ldots,c_m,b_0,\ldots,b_{n-m-1},
\qquad m=\lfloor n/2\rfloor,
\]
such that
\[
k(x_1,\ldots,x_n)^{\fS_n}=k(c_1,\ldots,c_m,b_0,\ldots,b_{n-m-1}).
\]
A Pfaffian construction, carried out over the integers, then yields a generator $p_k$ of the quadratic extension
\[
k(x_1,\ldots,x_n)^{\fA_n}/k(x_1,\ldots,x_n)^{\fS_n}
\]
satisfying the relation
\[
p_k^2+p_k=c_1+4c_2+\cdots+4^{m-1}c_m.
\]
Thus, in the new coordinates, the equation defining the quadratic extension is linear in one of the symmetric generators, with coefficient one. Eliminating this generator proves rationality in every characteristic, including characteristic two.

In view of Bogomolov's conjecture, it would be particularly interesting to develop analogous constructions for finite simple groups of Lie type.

\subsection*{Notation and conventions}
Let $R$ be a commutative ring. A square matrix $U=(u_{ij})$ over $R$ is called alternating if $U^t=-U$ and $U_{ii}=0$
for all $i$. For an alternating matrix $U=(u_{ij})$ of even size $2r$, its Pfaffian is defined by
\[
\Pf(U)\coloneqq \sum_{\sigma}\sgn(\sigma)
\prod_{i=1}^r u_{\sigma(2i-1),\sigma(2i)},
\]
where the sum runs over all $\sigma\in\fS_{2r}$ such that $\sigma(2i-1)<\sigma(2i)$ for $1\leq i\leq r$ and $\sigma(1)<\sigma(3)<\cdots<\sigma(2r-1)$.

For a square matrix $B$, we denote by $\adj(B)$ its adjugate (the transpose of its cofactor matrix), and by $\tr(B)$ its trace. We write $I$ for the identity matrix and $[A,B]=AB-BA$ for the commutator of two square matrices of the same size.

\subsection*{Acknowledgments}
ChatGPT-6.2 Astra assisted in developing the construction. The paper was written by the authors, who are responsible for its correctness.
The authors used ChatGPT-6.2 Astra and Claude Fable 5.2 for improving the exposition and proofreading. 

\section{Proof}

% \begin{theo}
% Let $k$ be a field and $n\geq 2$. Then the invariant field
% $k(x_1,\ldots,x_n)^{\mathfrak A_n}$, where $\mathfrak A_n$ acts by
% permuting the variables, is purely transcendental over $k$.
% \end{theo}

Set $E\coloneqq k(x_1,\ldots,x_n)$, $m\coloneqq \lfloor n/2\rfloor$,
$\varepsilon\coloneqq n-2m$. Consider the diagonal matrix
$$
D\coloneqq \operatorname{diag}(x_1,\ldots,x_n),
$$ 
let $e\coloneqq (1,\dots,1)^t\in E^n$, and set $J\coloneqq ee^t$. Consider the $n\times n$ matrix $L=(L_{ij})$ given by
\[
 L_{ii}=0,\qquad L_{ij}=\frac{1}{x_i-x_j}\quad(i\ne j).
\]
This is the Lax matrix of the  Calogero-Moser integrable system, with all momenta set to zero; see \cite[Section 2.7]{Etingof} for a detailed discussion of this setup, in connection with representation theory. 
Define 
$$
M\coloneqq LD.
$$
% A principal minor of $M$ indexed by a subset of $\{1,\ldots,n\}$
% is the corresponding principal minor of $L$ multiplied by
% $\prod_{i\in I}x_i$. 
As $L$ is alternating, all odd-order principal minors of $L$ vanish, and hence, as $M=LD$ and $D$ is diagonal, the same holds for $M$. It follows that the characteristic polynomial of $M$ has the form
\[
 g(z)\coloneqq \det(zI-M)=z^\varepsilon q(z^2),\qquad q(u)\coloneqq u^m+c_1u^{m-1}+\cdots+c_m,
\]
where $c_j\in E$ for $1\leq j\leq m$. We also set
\[
b_j\coloneqq \tr(DM^{2j})\in E\qquad(0\leq j<n-m).
\]
A permutation of the variables $x_1,\ldots,x_n$ conjugates $D,L,M$ by the same
permutation matrix and fixes $e$. By invariance of the trace and the characteristic polynomial under conjugation, it follows that $b_j,c_j\in E^{\mathfrak S_n}$. 

We have
\begin{align}\label{eqn:[D,L]}
    [D,L]= DL-LD=J-I.
\end{align}
Multiplying~\eqref{eqn:[D,L]} on the right by $D$ and
observing that $DM=DLD$ is alternating, we obtain
\begin{equation}\label{eq:weighted}
 DM-(M-I)D=JD,\qquad M^tD=-DM.
\end{equation} 
Multiplying the first identity in~\eqref{eq:weighted} on the right by $M^i$ and using the cyclicity of the trace and the identity $J=ee^t$, we obtain, for every $i\geq 0$,
\[
\tr(DM^i)=\tr(JDM^i)=e^tDM^ie.
\]
For odd $i=2j+1$, using the second identity in~\eqref{eq:weighted} and the fact that $DM$ is alternating, we obtain
\begin{equation}\label{eqn:moment1}
 e^tDM^{2j+1}e=(-1)^j(M^je)^t(DM)(M^je)=0.
\end{equation}
For even $i=2j$ with $0\leq j<n-m$, by the definition of $b_j$, we have
\begin{equation}\label{eqn:moment2}
e^tDM^{2j}e=b_j.
\end{equation}

\begin{lemm}\label{lem:cyclic}
The vectors 
$$
e,Me,\ldots,M^{n-1}e
$$ 
form a basis of the $E$-vector space $E^n$, and the polynomials $g(z)$ and $g(z-1)$ are relatively prime.
\end{lemm}

\begin{proof}
Let $s$ be an indeterminate over $k$, and let $M(s)$ be the matrix obtained from $M$ by setting $x_i=s^i$ for $1\leq i\leq n$. Observe that $M(s)$ is regular at $s=0$ and that $M(0)=-N$, where $N$ is the strictly lower triangular matrix whose entries below the diagonal are all equal to one.

For every $j\geq 0$, we have $(N^je)_i=\binom{i-1}{j}$. Thus, for $0\leq j<n$, the first $j$ entries of $M(0)^je$ vanish and its $(j+1)$-st entry is $(-1)^j$. It follows that
\[
\det(e,M(0)e,\ldots,M(0)^{n-1}e)=(-1)^{n(n-1)/2}\ne 0,
\]
which implies that $e,Me,\ldots,M^{n-1}e$ form a basis of $E^n$.

Finally, $g(z)$ and $g(z-1)$ specialize at $s=0$ to $z^n$ and $(z-1)^n$, respectively. Since the latter polynomials are relatively prime, their resultant is nonzero, and hence so is the resultant of $g(z)$ and $g(z-1)$, that is, $g(z)$ and $g(z-1)$ are also coprime.
\end{proof}

\begin{prop}\label{prop:symmetric}
We have
\[
 E^{\mathfrak S_n}=k(c_1,\ldots,c_m,b_0,\ldots,b_{n-m-1}),
\]
where the generators are algebraically independent over $k$.
\end{prop}

\begin{proof}
Set 
$$
K\coloneqq k(c_1,\ldots,c_m,b_0,\ldots,b_{n-m-1})\subseteq E^{\mathfrak S_n},\qquad F\coloneqq K[z]/(g).
$$
Let $T\in\End_K(F)$ be the endomorphism given by multiplication by $z$, and let 
$$
\phi\colon F\to K
$$ 
be the $K$-linear functional defined on the monomial basis $1,z,\ldots,z^{n-1}$ by
\[
 \phi(z^{2j})=b_j\quad(0\leq j<n-m),\qquad \phi(z^{2j+1})=0\quad(0\leq j<m).
\]
First, we observe that the $K$-linear endomorphism 
\begin{align}
    \label{eqn:endkf}
\operatorname{End}_K(F)\longrightarrow\operatorname{End}_K(F),
\qquad N\longmapsto NT-(T-I)N
\end{align}
is an isomorphism. 
Indeed, if $NT=(T-I)N$ for some $N\in\operatorname{End}_K(F)$, then 
$$
Ng(T)=g(T-I)N.
$$
Since $g(T)=0$ and $g(z)$ and $g(z-1)$ are relatively prime by Lemma~\ref{lem:cyclic}, B\'ezout's identity implies that $g(T-I)$ is invertible, and hence $N=0$. This shows that \eqref{eqn:endkf} is injective and therefore, by finite-dimensionality, an isomorphism.

It follows that
there is a unique $B\in\operatorname{End}_K(F)$ satisfying
\begin{equation}\label{eq:sylvester}
 BT-(T-I)B=1\otimes \phi,
 \qquad (1\otimes \phi)(f)=\phi(f)\,1,\quad\forall f\in F.
\end{equation}
By Lemma~\ref{lem:cyclic}, we have an $E$-linear isomorphism
\[
 F\otimes_K E\xlongrightarrow{\sim} E^n,\qquad f\longmapsto f(M)e.
\]
Under this isomorphism, $T$ corresponds to $M$, $1$ to $e$, and, by~\eqref{eqn:moment1} and~\eqref{eqn:moment2}, $\phi$ to the linear functional $e^tD$. Therefore, $1\otimes\phi$ corresponds to $JD$. By the first identity in~\eqref{eq:weighted} and the uniqueness of the solution of~\eqref{eq:sylvester} after extension of scalars to $E$, the endomorphism $B$ corresponds to $D$. We deduce that
\[
\det(tI-B)=\det(tI-D)=\prod_{i=1}^n(t-x_i)\in K[t].
\]
Since the coefficients of this polynomial generate $E^{\mathfrak S_n}$ over $k$, we conclude that
\[
E^{\mathfrak S_n}=K=k(c_1,\ldots,c_m,b_0,\ldots,b_{n-m-1}).
\]
As $\trdeg_k E^{\mathfrak S_n}=n$ and there are exactly $n$ generators, these generators are algebraically independent over $k$.
\end{proof}

Consider the integral domain
\[
 R\coloneqq \mathbb Z[x_1,\ldots,x_n,\Delta_x^{-1}],\qquad
 \Delta_x\coloneqq \prod_{i<j}(x_i-x_j).
\]
We define $D,L,M,e,J$ and the coefficients $c_j$ over $R$ by the same formulas as above, and set
\[
S\coloneqq 2M+J-I.
\]
Observe that $S$ is alternating, with entries
\[
S_{ii}=0,\qquad S_{ij}=\frac{x_i+x_j}{x_i-x_j}\quad(i\ne j).
\]
For an alternating $n\times n$ matrix $U$ over $R$, define $\pi(U)\in R$ by 
\[
 \pi(U)\coloneqq\begin{cases}
 \Pf(U),&n\text{ even},\\[3pt]
 \displaystyle\Pf\begin{pmatrix}U&e\\-e^t&0\end{pmatrix},&n\text{ odd},
 \end{cases}
\]
and set
\[
 p\coloneqq \frac{\pi(S)-1}{2}\in R[1/2].
\]

\begin{prop}\label{prop:orientation}
The element $p$ belongs to $R$ and satisfies the following properties:
\begin{enumerate}
\item For every $\sigma\in\mathfrak S_n$,
\[
\sigma(p)=\begin{cases}
p,& \sigma\in\mathfrak A_n,\\
-1-p,& \sigma\notin\mathfrak A_n.
\end{cases}
\]
\item In $R$ we have
\begin{equation}\label{eq:orientation}
p^2+p=\sum_{j=1}^m4^{j-1}c_j.
\end{equation}
\item For every field $k$, the image $p_k$ of $p$ under the natural map $R\to E$ belongs to $E^{\mathfrak A_n}\setminus E^{\mathfrak S_n}$.
\end{enumerate}
\end{prop}

\begin{proof}
Recall that the Pfaffian of an alternating matrix of even size whose entries above the diagonal are all equal to one is one; see, e.g., \cite[Proposition 2.3(c)]{pfaffian}. Since
\[
\frac{x_i+x_j}{x_i-x_j}=1+\frac{2x_j}{x_i-x_j},
\]
we have $\pi(S)\equiv 1\pmod{2R}$, and hence $p\in R$.

\medskip
\noindent (1) For an alternating matrix $U$ of even size over $R$ and a square matrix $H$ of the same size over $R$, we have
\[
\Pf(HUH^t)=\det(H)\Pf(U);
\]
see \cite[Proposition 2.3(b)]{pfaffian}. Let $\sigma\in\mathfrak S_n$ and let $P$ be the corresponding permutation matrix, so that $\sigma(S)=PSP^t$. Since $Pe=e$, applying the above identity with $H=P$ for even $n$ and with $H=\operatorname{diag}(P,1)$ for odd $n$ gives
\[
\sigma(\pi(S))=\sgn(\sigma)\pi(S),
\]
which, by the definition of $p$, implies~(1). 

\medskip
\noindent (2) We have
\[
\pi(S)^2=\det(J-S).
\]
Indeed, expanding the determinant by multilinearity in the columns and noting that all terms involving at least two columns of $J$ vanish, we obtain
\[
\det(J-S)=\det(-S)+e^t\adj(-S)e.
\]
If $n$ is even, then $\adj(-S)^t=\adj(S)=-\adj(-S)$. Since $R$ has no $2$-torsion, $\adj(-S)$ is alternating, so the second summand vanishes and
\[
\det(J-S)=\det(-S)=\det(S)=\Pf(S)^2=\pi(S)^2.
\]
On the other hand, if $n$ is odd, then $\det(S)=0$ and $\adj(-S)=\adj(S)$, so that
\[
\det(J-S)=e^t\adj(S)e=\det\begin{pmatrix}S&e\\-e^t&0\end{pmatrix}=\pi(S)^2.
\]
By the definition of $S$, we have $J-S=I-2M$, and hence
\[
(1+2p)^2=\pi(S)^2=\det(I-2M)=2^ng(1/2)=1+\sum_{j=1}^m4^jc_j.
\]
Subtracting $1$ and cancelling a factor of $4$ in the domain $R$ yields (2).

\medskip
\noindent (3) By (1), we have $p_k\in E^{\mathfrak A_n}$, and $p_k\in E^{\mathfrak S_n}$ if and only if $2p_k+1=0$ in $E$. If $\ch(k)=2$, then $2p_k+1=1\neq 0$. If $\ch(k)\ne 2$, the equality
\[
(1+2p_k)^2=1+\sum_{j=1}^m4^jc_j
\]
and the algebraic independence of the $c_j$ established in Proposition~\ref{prop:symmetric} imply that $2p_k+1\ne 0$.
\end{proof}

\begin{rema}
When $\ch(k)=2$, the relation~\eqref{eq:orientation} gives $p_k^2+p_k=c_1$, where $c_1$ is the Berlekamp discriminant \cite{berlekamp}, and $p_k$ is the classical Artin--Schreier generator; see also \cite{Abhyankar}.
\end{rema}

\begin{proof}[Proof of Theorem~\ref{thm:main}]
By Proposition~\ref{prop:orientation}(3), we have $p_k\in E^{\mathfrak A_n}\setminus E^{\mathfrak S_n}$. Since $[E^{\mathfrak A_n}:E^{\mathfrak S_n}]=2$, it follows that
\[
E^{\mathfrak A_n}=E^{\mathfrak S_n}(p_k).
\]
Combining this equality with Proposition~\ref{prop:symmetric}, we obtain
\[
E^{\mathfrak A_n}=k(p_k,c_1,\ldots,c_m,b_0,\ldots,b_{n-m-1}).
\]
The relation~\eqref{eq:orientation} of Proposition~\ref{prop:orientation}(2) allows us to eliminate $c_1$, yielding
\[
E^{\mathfrak A_n}=k(p_k,c_2,\ldots,c_m,b_0,\ldots,b_{n-m-1}),
\]
where the list $c_2,\ldots,c_m$ is empty if $m=1$. Since $\trdeg_k E^{\mathfrak A_n}=n$ and there are exactly $n$ generators, these generators are algebraically independent over $k$.
\end{proof}


\begin{thebibliography}{KWZ15}

\bibitem[AOS94]{Abhyankar}
S.~S. Abhyankar, J.~Ou, and A.~Sathaye,
\emph{Alternating group coverings of the affine line for characteristic two},
Discrete Math. \textbf{133} (1994), no.~1--3, 25--46.

\bibitem[Ber76]{berlekamp}
E.~R. Berlekamp,
\emph{An analog to the discriminant over fields of characteristic two},
J. Algebra \textbf{38} (1976), no.~2, 315--317.

\bibitem[Bog88]{bogomolov}
F.~A. Bogomolov,
\emph{The Brauer group of quotient spaces by linear group actions},
Math. USSR-Izv. \textbf{30} (1988), no.~3, 455--485.

\bibitem[Bog92]{bogomolovfinite}
F.~A. Bogomolov,
\emph{Stable cohomology of groups and algebraic varieties},
Mat. Sb. \textbf{183} (1992), no.~5, 3--28.

\bibitem[Eti07]{Etingof}
P.~Etingof,
\emph{Calogero--Moser systems and representation theory},
Zurich Lectures in Advanced Mathematics, European Mathematical Society, Z\"urich, 2007.

\bibitem[HK95]{hajjakang}
M.~Hajja and M.-C. Kang,
\emph{Some actions of symmetric groups},
J. Algebra \textbf{177} (1995), no.~2, 511--535.

\bibitem[KW14]{kangwang}
M.-C. Kang and B.~Wang,
\emph{Rational invariants for subgroups of $S_5$ and $S_7$},
J. Algebra \textbf{413} (2014), 345--363.

\bibitem[KWZ15]{kangwangzhou}
M.-C. Kang, B.~Wang, and J.~Zhou,
\emph{Invariants of wreath products and subgroups of $S_6$},
Kyoto J. Math. \textbf{55} (2015), no.~2, 257--279.

\bibitem[Kun10]{Kunyavski}
B.~Kunyavski\u{i},
\emph{The Bogomolov multiplier of finite simple groups},
in Cohomological and geometric approaches to rationality problems,
Progr. Math., vol.~282, Birkh\"auser Boston, Boston, MA, 2010, pp.~209--217.

\bibitem[Kuy60]{kuyk}
W.~Kuyk,
\emph{Over het omkeerprobleem van de Galoistheorie},
Ph.D. thesis, Vrije Universiteit Amsterdam, 1960.

\bibitem[Mae89]{maeda}
T.~Maeda,
\emph{Noether's problem for $A_5$},
J. Algebra \textbf{125} (1989), no.~2, 418--430.

\bibitem[Mer20]{merkurjev}
A.~S. Merkurjev,
\emph{Versal torsors and retracts},
Transform. Groups \textbf{25} (2020), no.~3, 843--858.

\bibitem[Noe13]{noether1913}
E.~Noether,
\emph{Rationale Funktionenk\"orper},
Jahresber. Deutsch. Math.-Verein. \textbf{22} (1913), 316--319.

\bibitem[Noe17]{noether1917}
E.~Noether,
\emph{Gleichungen mit vorgeschriebener Gruppe},
Math. Ann. \textbf{78} (1917), 221--229.

\bibitem[Pey08]{peyre}
E.~Peyre,
\emph{Unramified cohomology of degree $3$ and Noether's problem},
Invent. Math. \textbf{171} (2008), no.~1, 191--225.

\bibitem[Pla09]{plans}
B.~Plans,
\emph{On Noether's problem for central extensions of symmetric and alternating groups},
J. Algebra \textbf{321} (2009), no.~12, 3704--3713.

\bibitem[Sal84]{saltman}
D.~J. Saltman,
\emph{Noether's problem over an algebraically closed field},
Invent. Math. \textbf{77} (1984), no.~1, 71--84.

\bibitem[Sca26]{scavia}
F.~Scavia,
\emph{Noether's problem for $A_6$ and $A_7$},
2026, \href{https://arxiv.org/abs/2609.15163}{arXiv:2609.15163}.

\bibitem[Ste90]{pfaffian}
J.~R. Stembridge,
\emph{Nonintersecting paths, Pfaffians, and plane partitions},
Adv. Math. \textbf{83} (1990), no.~1, 96--131.

\end{thebibliography}
\end{document}